\documentclass[12pt,oneside]{article}
\usepackage[cp1251]{inputenc}
\usepackage[english,russian]{babel}
\usepackage{amsmath}
\usepackage{amssymb}
\usepackage{amsfonts,amsthm}
\usepackage{mathrsfs}
\usepackage{euscript}

\newtheoremstyle{theor}
  {3pt}
  {3pt}
  {\itshape}
  {}
  {\bfseries}
  {.}
  {.5em}
  {}

\newtheorem {theorem}    {Теорема}

\newtheorem {lemma}      {Лемма}

\newtheorem {remark}      {Замечание}

\newtheorem {problem}      {Проблема}

\newtheorem {proposition}      {Предложение}

\newtheorem {corollary}    {Следствие}

\newtheorem {example}    {Пример}

\newtheorem {definition}    {Определение}

\newcommand{\R}{\mathbb R}
\newcommand{\N}{\mathbb N}

\allowdisplaybreaks[2]

\begin{document}
\selectlanguage{english}
\makeatletter
\renewcommand{\theorem}{\@thm{\let\thm@swap\@gobble\th@plain}{theorem}{Theorem}}
\renewcommand{\lemma}{\@thm{\let\thm@swap\@gobble\th@plain}{lemma}{Lemma}}
\renewcommand{\remark}{\@thm{\let\thm@swap\@gobble\th@plain}{remark}{Remark}}
\renewcommand{\problem}{\@thm{\let\thm@swap\@gobble\th@plain}{problem}{Problem}}
\renewcommand{\proposition}{\@thm{\let\thm@swap\@gobble\th@plain}{proposition}{Proposition}}
\renewcommand{\corollary}{\@thm{\let\thm@swap\@gobble\th@plain}{corollary}{Corollary}}
\renewcommand{\example}{\@thm{\let\thm@swap\@gobble\th@plain}{example}{Example}}
\renewcommand{\definition}{\@thm{\let\thm@swap\@gobble\th@plain}{definition}{Definition}}
\makeatother

\begin{flushleft}
\end{flushleft}

\begin{center}
{\Large On Sharp Weighted Uniqueness Conditions in Zalcman's Problem}
\end{center}

\begin{center}
{\large Valery V. Volchkov, Vitaly V. Volchkov}
\end{center}

\begin{abstract}
We study Zalcman's problem of uniquely determining a locally integrable function on a cube from its integrals over cubes whose faces are parallel to those of the original cube and whose sizes are proportional to the distance from their centers to the boundary of the original cube. In dimension two, we establish sharp power-type and logarithmic uniqueness conditions expressed in terms of weighted integrals of the absolute value of the function. We prove a uniqueness theorem for functions integrable on the intersection of the square with some neighborhood of each of its boundary points other than the vertices. In particular, Zalcman's question is answered affirmatively for all values of the parameter $\alpha\in(0,1]$. In dimensions at least three, we obtain sharp uniqueness conditions for weights containing an additional term that vanishes outside suitably chosen regions near intersections of faces.
\end{abstract}

\begin{center}
 {\bf\S~1. Introduction}
\end{center}
One of the fundamental problems of integral geometry is the unique determination of a function from its integrals over sets in a prescribed family. In the classical Pompeiu problem, this family consists of all images of a fixed set under rigid motions of the ambient space. The connection of this problem with spectral synthesis and convolution equations has been studied extensively (see~\cite{Zalcman1972,BrownSchreiberTaylor1973}, the surveys~\cite{Zalcman survey 1}-\cite{Bagchi Sitaram}, and the monographs~\cite{Kluw}-\cite{Birk}).

When the sizes of the sets of integration depend on their location, the corresponding integral condition cannot, in general, be reduced to a convolution equation with a fixed kernel. One problem of this kind is L.~Zalcman's problem for squares of variable size, which can be formulated as follows (see~\cite{Berenstein1973,thompson1980}).

Let $f$ be continuous on the closed square $[0,1]^2$, and let $0<\alpha\le1$. For any point $y$ in the open square, let $Q(y)$ denote the largest closed square centered at $y$, with sides parallel to the coordinate axes, and contained in $[0,1]^2$. Let $Q_\alpha(y)$ be the image of $Q(y)$ under the homothety with center $y$ and ratio $\alpha$. Does the condition
\[
 \int_{Q_\alpha(y)}f(x)\,dx=0,\quad y\in(0,1)^2
\]
imply that $f$ vanishes identically?

Zalcman himself obtained an affirmative answer
for $\alpha=1$ and $\alpha=1/3$.
The case $\alpha=1/2$ was considered in the survey by
C.A.~Berenstein~\cite{Berenstein1973}.
In 1980, K.W.~Thompson and T.~Schonbek~\cite{thompson1980},
using geometric arguments, extended
Zalcman's result to all parameter values of the form
\[
 \alpha=\dfrac{n}{n+2},\quad n\in\mathbb{N}.
\]
In 1992, K.W.~Thompson~\cite{Thompson1992} gave an affirmative
answer to Zalcman's question for all $\alpha\in[3/4,\,1)$. In~\cite{Volchkovs}, this result was extended
to $\alpha\in[1/\sqrt3,\,1)$, and higher-dimensional analogues of Zalcman's problem for cubes were also studied. In particular, an affirmative answer was obtained for functions infinitely differentiable on the closed cube for every $0<\alpha<1$.
Analogues of Zalcman's problem for equilateral triangles and regular tetrahedra were studied in~\cite{Fesh2010}.

In the present paper, Zalcman's problem for cubes is investigated in the broader class of locally integrable functions. We introduce the notation to be used throughout. Let
\[
 n\ge2,\quad S=(0,1)^n,\quad \|x\|_\infty=\max_{1\le j\le n}|x_j|.
\]
For $x\in S$, put
\[
 d_j(x)=\min(x_j,1-x_j),\quad d(x)=\min_{1\le j\le n}d_j(x).
\]
The quantity $d(x)$ is the distance from $x$ to the boundary of the cube both in the Euclidean metric and in the metric induced by the norm $\|\cdot\|_\infty$. For $y\in S$ and $0<\alpha\le1$, let $Q_\alpha(y)$ denote the cube
\[
 Q_\alpha(y)=\{x\in\R^n: \|x-y\|_\infty\le\alpha d(y)\}.
\]

We consider functions $f\in L^1_{\mathrm{loc}}(S)$ satisfying the condition
\begin{equation}\label{zero}
 \int_{Q_\alpha(y)}f(x)\,dx=0,\quad y\in S.
\end{equation}
For $\alpha=1$, the Lebesgue integrals are assumed to be finite. For $\alpha<1$, each cube $Q_\alpha(y)$ is contained in $S$.

In dimension two, we establish sharp power-type and logarithmic uniqueness conditions in terms of weighted integrals of the absolute value of the function. We also prove uniqueness for functions integrable on the intersection of the square with some neighborhood of each of its boundary points other than the vertices. In particular, Zalcman's question is answered affirmatively for all $0<\alpha\le1$. In dimensions at least three, we obtain sharp conditions for weights containing an additional term that vanishes outside suitably chosen regions near intersections of faces.

The main results are stated in \S~2. The two-dimensional theorems are proved in \S\S~3 and~4. Auxiliary results and the higher-dimensional uniqueness theorem are proved in \S~5. In \S~6, we construct nonzero solutions of equation~\eqref{zero} and establish the sharpness of the stated growth rates. The case $\alpha=1$ is treated in \S~7.

\begin{center}
 {\bf\S~2. Main Results}
\end{center}
Throughout the paper, except when $\alpha=1$, we set
\[
 q=\frac{1-\alpha}{1+\alpha},\quad \beta=1-q,\quad
 A=\frac1{1+q},\quad 0<\alpha<1.
\]
For $0<\varepsilon<1/2$, let $S_\varepsilon$ denote the closed cube
\[
 S_\varepsilon=[\varepsilon,1-\varepsilon]^n.
\]
We write $[t]$ for the integer part of $t$. All asymptotic relations involving $\varepsilon$ are understood as $\varepsilon\to0+$.

We first consider the two-dimensional case. Put $e(x)=\max(d_1(x),d_2(x))$. Then $e(x)$ is the distance from $x$ to the set of vertices of the square in the metric induced by the norm $\|\cdot\|_\infty$.
We investigate uniqueness in terms of the weighted integral
\begin{equation}\label{W}
 W_{\eta,\phi}(\varepsilon)=\int_{S_\varepsilon}|f(x)|\frac{\phi(e(x))}{d(x)^\eta}\,dx,
 \quad 0<\varepsilon<1/2.
\end{equation}
Here $\eta\ge0$, and $\phi\colon(0,1/2]\to(0,\infty)$ is a finite-valued nondecreasing function satisfying
\begin{equation}\label{phicond}
 \int_0^{1/2}\frac{\phi(t)}{t}\,dt<\infty.
\end{equation}

Set
\[
 B_\eta(\varepsilon)=
 \begin{cases}
 \ln(1/\varepsilon),&\eta=0,\\
 \varepsilon^{-\eta},&\eta>0 .
 \end{cases}
\]

The symbol $\asymp$ means that the ratio of the two quantities is bounded above and below by positive constants for all sufficiently small $\varepsilon$.

\begin{theorem}\label{main}
Suppose that
 $n=2$, $0<\alpha<1$,
the function $f$ satisfies~\eqref{zero}, $\eta\ge0$, and the positive nondecreasing function $\phi$ satisfies~\eqref{phicond}. If
\begin{equation}\label{liminf}
 W_{\eta,\phi}(\varepsilon)=O(B_\eta(\varepsilon)),\quad
 \liminf_{\varepsilon\to0+}\frac{W_{\eta,\phi}(\varepsilon)}{B_\eta(\varepsilon)}=0,
\end{equation}
then $f=0$ almost everywhere in $S$.

For each $\alpha\in(0,1)$, there exists a nonzero solution $f_*\in C^\infty(S)$ of equation~\eqref{zero} for which, for every $\eta\ge0$ and every admissible $\phi$, one has
\begin{equation}\label{sharp}
 \int_{S_\varepsilon}|f_*(x)|\frac{\phi(e(x))}{d(x)^\eta}\,dx
 \asymp B_\eta(\varepsilon),\quad\varepsilon\to0+.
\end{equation}

\end{theorem}

In particular, Theorem~\ref{main} gives the uniqueness condition $W_{\eta,\phi}(\varepsilon)=o(B_\eta(\varepsilon))$. Estimate~\eqref{sharp} shows that $o$ cannot be replaced by $O$ in this condition.

For
\[
 \eta>0,\quad 0<\mu<\eta
\]
we may take $\phi(t)=t^\mu$. The weight $e^\mu/d^\eta$ then tends to infinity as one approaches any boundary point, since
\[
 e\ge d,\quad e^\mu/d^\eta\ge d^{\mu-\eta}.
\]
For this weight, the uniqueness condition takes the form
\[
 \int_{S_\varepsilon}|f(x)|\frac{e(x)^\mu}{d(x)^\eta}\,dx
   =o(\varepsilon^{-\eta}).
\]
For
\[
 \eta=0,\quad \mu>0
\]
we obtain another sharp criterion
\[
 \int_{S_\varepsilon}|f(x)|e(x)^\mu\,dx
   =o\left(\ln\frac1\varepsilon\right).
\]
In the latter case, the weight tends to zero near the vertices of the square but remains bounded away from zero in a neighborhood of every other boundary point.

\begin{corollary}\label{sqrt}
Suppose that $n=2$, $0<\alpha<1$,
and that $f$ satisfies~\eqref{zero}. Then the condition
\begin{equation}\label{sqrtcrit}
 \int_{S_\varepsilon}
 |f(x)|\frac{(d_1(x)+d_2(x))^{3/4}}{\sqrt{d_1(x)d_2(x)}}\,dx
      =o(\varepsilon^{-1/2})
\end{equation}
implies that $f=0$ almost everywhere in $S$. The growth rate in~\eqref{sqrtcrit} is sharp.
\end{corollary}

Next, we associate
with $f$ the following four functions
\[
 \begin{aligned}
 f_L(a,t)&=f(a,t), & f_R(a,t)&=f(1-a,t),\\
 f_B(a,t)&=f(t,a), & f_T(a,t)&=f(t,1-a).
 \end{aligned}
\]
The indices $L$, $R$, $B$, and $T$ correspond to the left, right, bottom, and top sides of the square, respectively. In what follows, $i$ denotes any one of these indices.
For a closed interval $J\subset(0,1)$ and a parameter $0<\varepsilon<q$, put
\[
 L_{i,J}(\varepsilon)=\int_\varepsilon^{\varepsilon/q}
                  \int_J |f_i(s,t)|\,dt\,ds.
\]

\begin{theorem}\label{local}
Suppose that $n=2$, $0<\alpha<1$,
and that $f$ satisfies~\eqref{zero}. Assume that for some $\delta_0\in(0,1/2)$,
\begin{equation}\label{moment}
 \sum_i\int_0^{\delta_0}a\int_{1/4}^{3/4}|f_i(a,t)|\,dt\,da<\infty
\end{equation}
and that there exists a nonincreasing sequence $\varepsilon_\nu\to0$ such that
\begin{equation}\label{localmass}
 \lim_{\nu\to\infty} L_{i,J}(\varepsilon_\nu)=0
\end{equation}
for each index $i$ and every closed interval $J\subset(0,1)$.
Then $f=0$ almost everywhere in $S$.
\end{theorem}

\begin{corollary}\label{side}
Suppose that $n=2$, $0<\alpha<1$.
If $f$ satisfies~\eqref{zero} and for each point $y\in\partial S$ other than the vertices of the square there exists an open neighborhood $U_y$ of $y$ such that
\[
 \int_{S\cap U_y}|f(x)|\,dx<\infty,
\]
then $f=0$ almost everywhere in $S$.
\end{corollary}

We now turn to the higher-dimensional case. For any $n\ge2$, let $d_{(1)}\le\cdots\le d_{(n)}$ denote the numbers $d_1,\ldots,d_n$ arranged in nondecreasing order, so that $d=d_{(1)}$. Introduce the weight
\begin{equation}\label{natural}
 w_0(x)=d(x)^{-\eta}\prod_{j=2}^n\phi(d_{(j)}(x)),
\end{equation}
where $\eta\ge0$ and $\phi$ is a positive, nondecreasing, finite-valued function satisfying~\eqref{phicond}. For $n=2$, this weight coincides with that in~\eqref{W}. In particular, taking
\[
 \phi(t)=t^\mu,\quad \mu>0 
\]
we obtain
\[
 w_0(x)=d(x)^{-\eta-\mu}\prod_{j=1}^n d_j(x)^\mu .
\]

For $n\ge3$, an additional term is used below in the proof of sufficiency. Choose numbers $qA<u<v<1/2$. Let
\[
 C_*=\max\left(\frac{\beta}{v-u},\frac2u\right),
 \quad C_0>2+\frac{vC_*}{q^2},\quad
 \mathcal G=\bigcup_{k=0}^\infty q^k[u,v].
\]
Define the set
\begin{equation}\label{omega}
 \begin{aligned}
  \Omega=\{x\in S: \ &\text{there exists }j\in\{1,\ldots,n\},\\
 &d_j(x)\in\mathcal G,\quad
 2d(x)\le d_j(x)\le C_0 d(x)\}.
 \end{aligned}
\end{equation}
For small $d(x)$, points $x\in\Omega$ lie near intersections of faces, since their distances to two distinct faces are small and comparable.
Let $\chi_E$ denote the characteristic function of a set $E$, equal to one on $E$ and zero outside $E$. Set
\begin{equation}\label{ndweight}
 \begin{gathered}
 \Gamma_n=\frac{n\ln(2^n-1)}{\ln(1+\beta)},\quad
 P>\eta+n-1+\Gamma_n,\\
 w=w_0+d^{-P}\chi_{\Omega}.
 \end{gathered}
\end{equation}
All the parameters of the weight are fixed independently of $f$.
Put
\[
 W_f(\varepsilon)=\int_{S_\varepsilon}|f(x)|w(x)\,dx .
\]

\begin{theorem}\label{ndmain}
Suppose that
 $n\ge3$, $0<\alpha<1$
and that condition~\eqref{zero} holds. If
\begin{equation}\label{ndassum}
 W_f(\varepsilon)=O(B_\eta(\varepsilon)),\quad
 \liminf_{\varepsilon\to0+}\frac{W_f(\varepsilon)}{B_\eta(\varepsilon)}=0,
\end{equation}
then $f=0$ almost everywhere in $S$.

For every admissible choice of $\alpha,u,v,C_0$, there exists a nonzero solution $f_*\in C^\infty(S)$ of equation~\eqref{zero}, vanishing on $\Omega$, for which the following estimate holds for all $\eta,\phi,P$ satisfying the stated conditions:
\begin{equation}\label{ndsharp}
 W_{f_*}(\varepsilon)=\int_{S_\varepsilon}|f_*(x)|w_0(x)\,dx\asymp B_\eta(\varepsilon).
\end{equation}
\end{theorem}

In particular, Theorem~\ref{ndmain} gives the uniqueness condition $W_f(\varepsilon)=o(B_\eta(\varepsilon))$. For
\[
 \eta>0,\quad \phi(t)=t^\mu,\quad 0<\mu<\eta/(n-1)
\]
the weight $w_0$ is bounded below by $d^{-\eta+(n-1)\mu}$ and tends to infinity as one approaches any boundary point. Taking $\eta=0$, $\phi(t)=t^\mu$, $\mu>0$, we obtain a sharp logarithmic criterion.
\begin{theorem}\label{endpoint}
Suppose that $n=2$, $0<\alpha<1$.
Then condition~\eqref{zero} implies that $f=0$ almost everywhere in $S$.
\end{theorem}

\newpage
\begin{center}
 {\bf\S~3. Auxiliary Results for the Two-Dimensional Case}
\end{center}
In this and the following section, we consider the square $S=(0,1)^2$. For an open set $G\subset\R^m$, we denote by $W^{1,1}_{\rm loc}(G)$ the space of locally integrable functions all of whose first-order distributional partial derivatives are also locally integrable.

In the proofs, $C_q$ denotes a positive constant depending only on $q$; its value may vary from one inequality to another. Let $\delta_0$ be the number in condition~\eqref{moment} of Theorem~\ref{local} when this condition is assumed, and an arbitrary number in $(0,1/2)$ otherwise. Let $0<a<\delta$, where $\delta>0$ is sufficiently small and $\delta<\min(1/16,q/4,\delta_0)$. Set
\[
 h=\beta a,\quad H_i(a,t)=\int_{qa}^a f_i(s,t)\,ds,\quad
 P_i(a,t)=\int_{qa}^a\int_{1/2}^t f_i(s,v)\,dv\,ds .
\]
The function $P_i$ is continuous on $(0,\delta)\times(0,1)$, and $H_i$ is locally integrable. Let $I_i(a)$ denote the integral
\[
 I_i(a)=\int_{qa}^{a}|H_i(a,b)|\,db.
\]

\begin{lemma}\label{per}
For every $0<a<\delta$, one has
\[
 P_i(a,b+h)=P_i(a,b),\quad qa\le b\le1-a.
\]
For each such $a$, the values of $H_i(a,\cdot)$ at points of the interval $[qa,1-qa]$ differing by $h$ agree almost everywhere. The integral of this function over any interval of length $h$ contained in $[qa,1-qa]$ is zero. For every $k\in\N$ and almost every $(a,b)$ such that $qa<b<b+kh<1-qa$, one has
\begin{equation}\label{chain}
 k\beta H_i(a,b)=-\int_b^{b+kh}g_i(a,v)\,dv,\quad
 g_i(a,v)=f_i(a,v)-q f_i(qa,v).
\end{equation}
\end{lemma}
\begin{proof}
Consider the integral of $f_i$ over the square
\[
 Q=[qa,a]\times[b,b+h].
\]
The coordinates of the center of this square are $(1+q)a/2$ and $b+h/2$. The inequalities $qa\le b\le1-a$ imply that
\[
 (1+q)a/2\le b+h/2\le1-(1+q)a/2.
\]
Consequently, the distance from the center of $Q$ to the boundary of $S$ is $(1+q)a/2$. Since $\alpha(1+q)a=h$, the square $Q$ belongs to the family of squares of integration. By Fubini's theorem and the integral condition on $f$, we obtain
\[
 P_i(a,b+h)-P_i(a,b)=\int_b^{b+h}H_i(a,t)\,dt=0.
\]
The function $P_i(a,\cdot)$ is absolutely continuous on every closed interval contained in $(0,1)$. Differentiating the last equality with respect to $b$, we find that the values of $H_i$ at points differing by $h$ agree almost everywhere. The same equality implies that the integral of $H_i$ over any admissible interval of length $h$ is zero.

By Fubini's theorem and the differentiation formula for Lebesgue integrals with variable limits, the function $P_i$ belongs to $W^{1,1}_{\rm loc}((0,\delta)\times(0,1))$. Its weak derivatives are given by
\[
 \frac{\partial P_i}{\partial t}(a,t)=H_i(a,t),\quad
 \frac{\partial P_i}{\partial a}(a,t)=\int_{1/2}^t g_i(a,v)\,dv.
\]
Local integrability of the right-hand sides follows from the assumption on $f$ by the change of variable $a\mapsto qa$ in the terms involving $f_i(qa,v)$. For fixed $k$, iterating the periodicity relation $k$ times gives $P_i(a,b+k\beta a)=P_i(a,b)$. The Jacobian of the transformation $(a,b)\mapsto(a,b+k\beta a)$ is one. Applying the chain rule in $W^{1,1}_{\rm loc}$, we obtain
\[
 \frac{\partial P_i}{\partial a}(a,b+k\beta a)
 +k\beta H_i(a,b+k\beta a)
 =\frac{\partial P_i}{\partial a}(a,b).
\]
Substituting the expressions for the derivatives and using the equality $H_i(a,b+kh)=H_i(a,b)$ almost everywhere, we arrive at~\eqref{chain}. The exceptional sets for all $k$ can be combined, since there are only countably many of them. By Fubini's theorem, for almost every $a$, equality~\eqref{chain} holds for every admissible integer $k$ and almost every corresponding $b$.
\end{proof}

The following lemma estimates the integrals of $|H_i|$ in terms of the values of $f_i$ in neighborhoods of intervals containing no vertices of the square.

\begin{lemma}\label{average}
For almost every $a\in(0,\delta)$, the following inequality holds:
\begin{equation}\label{averageest}
 I_i(a)\le C_q a^3\int_{1/4}^{3/4}
              \bigl(|f_i(a,t)|+q|f_i(qa,t)|\bigr)\,dt.
\end{equation}
Condition~\eqref{moment} implies that
\begin{equation}\label{B}
 \mathcal B=\sum_i\int_0^\delta I_i(a)\frac{da}{a^2}<\infty.
\end{equation}
\end{lemma}
\begin{proof}
By Lemma~\ref{per}, we may fix an $a$ for which equality~\eqref{chain} holds for every admissible $k\in\N$, and put $k=[1/(4h)]+1$. Then

\[
 1/4<kh\le1/4+h\le5/16,\quad 1/(k\beta)=a/(kh)\le4a.
\]
For any
\[
 c\in[1/4,3/8],\quad b\in[c,c+h]
\]
we have $b,b+kh\in[1/4,3/4]\subset[qa,1-qa]$. Consider the function
\[
 T(b)=\int_b^{b+kh}g_i(a,v)\,dv .
\]
Equality~\eqref{chain} and Lemma~\ref{per} imply that
\[
 \int_c^{c+h}T(b)\,db=0.
\]
For any $b_1,b_2\in[c,c+h]$, we have
\[
 |T(b_1)-T(b_2)|\le
 \int_c^{c+h}|g_i(a,v)|\,dv+
 \int_{c+kh}^{c+kh+h}|g_i(a,v)|\,dv .
\]
Since the integral of $T$ over $[c,c+h]$ is zero, we have
\[
 |T(b_1)|\le \frac1h\int_c^{c+h}|T(b_1)-T(b_2)|\,db_2.
\]
Hence $|T(b_1)|$ is bounded above by the indicated sum of two integrals. By periodicity, the integral of $|H_i|$ over any admissible interval of length $h$ equals $I_i(a)$. This gives the inequality
\[
 I_i(a)\le4ah\left(
 \int_c^{c+h}|g_i(a,v)|\,dv+
 \int_{c+kh}^{c+kh+h}|g_i(a,v)|\,dv\right).
\]
Integrating this inequality over $c\in[1/4,3/8]$, we obtain
\[
 \begin{aligned}
 I_i(a)&\le C_q ah^2\int_{1/4}^{3/4}|g_i(a,v)|\,dv\\
 &\le C_q a^3\int_{1/4}^{3/4}|g_i(a,v)|\,dv,
 \end{aligned}
\]
which yields inequality~\eqref{averageest}. Integrating inequality~\eqref{averageest} with weight $a^{-2}$, we get
\[
 \begin{aligned}
 \int_0^\delta I_i(a)\frac{da}{a^2}
 &\le C_q\int_0^\delta a\int_{1/4}^{3/4}|f_i(a,t)|\,dt\,da\\
 &\quad+\frac{C_q}{q}\int_0^{q\delta}s\int_{1/4}^{3/4}|f_i(s,t)|\,dt\,ds .
 \end{aligned}
\]
Summing over $i$ and using condition~\eqref{moment}, we obtain~\eqref{B}.
\end{proof}

Set
\[
 \begin{gathered}
 D_\delta=\{(a,t): 0<a<\delta,\ qa<t<1-qa\},\\
 J(a)=(qa,a/q)\cup(1-a/q,1-qa).
 \end{gathered}
\]
For the chosen $\delta$, we have $J(a)\subset(qa,1-qa)$.

\begin{lemma}\label{primitive}
Assume that conditions~\eqref{moment} and~\eqref{localmass} hold. Then the series
\begin{equation}\label{U}
 U_i(a,t)=\sum_{j=0}^\infty H_i(q^ja,t)
\end{equation}
converges absolutely almost everywhere on $D_\delta$ and in $L^1_{\rm loc}$. Moreover, the following estimate holds:
\begin{equation}\label{N}
 \mathcal N=\sum_i\int_0^\delta\frac{da}{a}\int_{J(a)}|U_i(a,t)|\,dt
     \le C_q\delta\mathcal B.
\end{equation}
In the sense of distributions on $D_\delta$, one has
\begin{equation}\label{der}
 \frac{\partial U_i}{\partial a}=f_i.
\end{equation}
\end{lemma}
\begin{proof}
For $s=q^ja\le a$, the interval $[qa,1-qa]$ is contained in $[qs,1-qs]$. Since $H_i(s,\cdot)$ is periodic with period $\beta s$, we have the inequalities
\[
 \int_{qa}^{1-qa}|H_i(s,t)|\,dt\le C_q I_i(s)/s,\quad
 \int_{J(a)}|H_i(s,t)|\,dt\le C_q aI_i(s)/s.
\]
To obtain the second inequality, partition each of the two intervals forming $J(a)$ into intervals of length $\beta s$ and, possibly, one shorter interval. By periodicity of $H_i(s,\cdot)$, the integral of its absolute value over each of these intervals is at most $I_i(s)$, and the number of such intervals is at most $C_q a/s$. Thus both the integral of the sum of absolute values over $D_\delta$ with respect to $da\,dt$ and the integral of that sum over the region $t\in J(a)$ with respect to $da\,dt/a$ are bounded above by
\[
 \begin{aligned}
 C_q\sum_{j=0}^\infty\int_0^\delta\frac{I_i(q^ja)}{q^ja}\,da
 &=C_q\int_0^\delta\frac{I_i(s)}s
                \sum_{\{j: s\le q^j\delta\}}q^{-j}\,ds\\
 &\le C'_q\delta\int_0^\delta I_i(s)\frac{ds}{s^2}.
 \end{aligned}
\]
The last estimate follows from the inequality
\[
 \sum_{\{j: s\le q^j\delta\}}q^{-j}
 \le\frac{\delta}{(1-q)s}.
\]
The interchanges of integrals and series are justified by Fubini's theorem for nonnegative functions, with summation regarded as integration with respect to counting measure. The finiteness of the last integral follows from condition~\eqref{B}. This establishes the absolute convergence of the series~\eqref{U} almost everywhere and in $L^1_{\rm loc}$, as well as inequality~\eqref{N}.

We now prove~\eqref{der}. For $a\ge\varepsilon_\nu$, set
\[
 U_i^\nu(a,t)=\int_{\varepsilon_\nu}^a f_i(s,t)\,ds
\]
and choose the largest integer $m\ge0$ such that $q^ma\ge\varepsilon_\nu$. Then $q^ma<\varepsilon_\nu/q$, and
\[
 U_i^\nu(a,t)=\sum_{j=0}^{m-1}H_i(q^ja,t)
                         +\int_{\varepsilon_\nu}^{q^ma}f_i(s,t)\,ds.
\]
Let $D\subset D_\delta$ be an arbitrary compact set. On $D$, the integer $m$ tends to infinity uniformly in $a$. The absolute value of the difference between the sum of the series~\eqref{U} and its partial sum is bounded by the sum of the absolute values of the terms with indices at least $m$. By the absolute convergence in $L^1$ established above, this difference tends to zero in $L^1$ on $D$. The second coordinates of the points of $D$ lie in a closed interval $J$ contained in $(0,1)$. The integral of the absolute value of the remainder over $D$ is at most $\delta L_{i,J}(\varepsilon_\nu)$, which tends to zero by condition~\eqref{localmass}. Consequently, $U_i^\nu\to U_i$ in $L^1_{\rm loc}$. For sufficiently large $\nu$, the equality $\partial U_i^\nu/\partial a=f_i$ holds in a neighborhood of $D$. Passing to the limit in the sense of distributions gives~\eqref{der}.
\end{proof}

\begin{lemma}\label{contraction}
Under the assumptions of Lemma~\ref{primitive}, one has
\begin{equation}\label{BN}
 \mathcal B\le C_q\mathcal N,
\end{equation}
where the constants in~\eqref{N} and~\eqref{BN} are independent of $\delta$.
\end{lemma}
\begin{proof}
We first consider the left side of the square. For almost every $b\in(qa,a)$, there exists an integer $k\ge1$ such that $t=b+k\beta a\in(1-a,1-qa)$. Indeed, the intervals $(qa,a)$ and $(1-a,1-qa)$ have the same length $h=\beta a$. Unless $b$ is congruent modulo $h$ to an endpoint of the second interval, there is a unique number $t\in(1-a,1-qa)$ differing from $b$ by an integer multiple of $h$. Apart from finitely many points, the correspondence $b\mapsto t$ preserves Lebesgue measure, since on each interval on which $k$ is constant it is a translation by an integer multiple of $h$. Put $c=1-t$. The map $b\mapsto c$ also preserves measure and maps $(qa,a)$ onto itself, up to finitely many points. For the quantity $\lambda(a,b)$ we have
\[
 \lambda(a,b)=\frac1{k\beta}=\frac a{t-b},\quad a\le \lambda(a,b)\le\frac a{1-2\delta}.
\]

By~\eqref{der}, Fubini's theorem, and the one-dimensional characterization of weak derivatives, the values of $U_i$ may be modified on a set of two-dimensional measure zero so that, for almost every $t$, the function $a\mapsto U_i(a,t)$ is locally absolutely continuous on the interval of values of $a$ for which $(a,t)\in D_\delta$. Its derivative equals $f_i(\cdot,t)$ almost everywhere. For almost every $a$, this property holds both at $t=a$ and at $t=qa$, since multiplication by $q$ preserves null sets. Hence, for almost every $(a,b)$ satisfying $qa<b<a$, the following equalities hold:
\[
 \begin{aligned}
 \int_{qa}^b g_L(a,v)\,dv
    &=U_B(b,a)-qU_B(b,qa)+C_1(a),\\
 \int_t^{1-qa}g_L(a,v)\,dv
    &=U_T(c,a)-qU_T(c,qa)+C_2(a).
 \end{aligned}
\]
The constants $C_1(a)$ and $C_2(a)$ are independent of $b$. Indeed, for fixed $a$, the derivative of $U_B(b,a)-qU_B(b,qa)$ with respect to $b$ equals $g_L(a,b)$ almost everywhere. Similarly, the derivative of $U_T(c,a)-qU_T(c,qa)$ with respect to $c$ equals $g_L(a,1-c)$. A change of variable gives
\[
 \int_t^{1-qa}g_L(a,v)\,dv
 =\int_{qa}^c g_L(a,1-v)\,dv.
\]
Thus, in each of the two equalities, the difference between the corresponding absolutely continuous functions is constant on $(qa,a)$. The points $(b,a)$ and $(b,qa)$ at which $U_B$ is evaluated, and the points $(c,a)$ and $(c,qa)$ at which $U_T$ is evaluated, belong to $D_\delta$, since
\[
 qa<b<a,\quad qa<c<a.
\] Moreover, on each of the countably many regions on which $k$ is constant, $c=1-b-k\beta a$. On each such region, the absolute values of the Jacobians of the changes of variables from $(a,b)$ to the indicated pairs are $1$ or $q$. Therefore modifying the values of the functions $U_i$ on sets of two-dimensional measure zero affects neither the equalities that hold almost everywhere nor the subsequent integral estimates.

Write $L(a,b)=U_B(b,a)-qU_B(b,qa)$,
$T(a,b)=U_T(c,a)-qU_T(c,qa)$. Expressing the integral over $[b,t]$ as the difference between the integral over $[qa,1-qa]$ and the integrals over the two remaining intervals, we deduce from~\eqref{chain} that
\[
 H_L(a,b)=\lambda(a,b)\bigl(L(a,b)+T(a,b)-C_3(a)\bigr)
\]
where $C_3(a)$ is independent of $b$. Introduce the quantity
\[
 \begin{aligned}
 E(a)=\sum_i\int_{qa}^a\big(&|U_i(b,a)|+|U_i(b,qa)|\\
                  &+|U_i(b,1-a)|+|U_i(b,1-qa)|\big)\,db .
 \end{aligned}
\]
We prove the inequality
\begin{equation}\label{Eest}
 \int_0^\delta E(a)\frac{da}{a}\le C_q\mathcal N.
\end{equation}
We have
\[
 \begin{aligned}
 \int_0^\delta\frac{da}{a}\int_{qa}^a|U_i(b,a)|\,db
 &\le\int_0^\delta\frac{db}{b}\int_b^{b/q}|U_i(b,v)|\,dv,\\
 \int_0^\delta\frac{da}{a}\int_{qa}^a|U_i(b,qa)|\,db
 &\le\frac1q\int_0^\delta\frac{db}{b}\int_{qb}^b|U_i(b,v)|\,dv.
 \end{aligned}
\]
In the first inequality we used $b<a<b/q$. In the second, we made the change of variable $v=qa$, which gives $qb<v<b$. For the terms in which the second variable of $U_i$ takes the values $1-a$ and $1-qa$, the same estimates apply with $v$ replaced by $1-v$. All the resulting integrals with respect to $v$ are bounded by the integral over $J(b)$ in the expression for $\mathcal N$ in~\eqref{N}. Summing over $i$, we obtain inequality~\eqref{Eest}.

In particular, $E(a)<\infty$ almost everywhere. Since the map $b\mapsto c$ preserves measure, the functions $L(a,\cdot)$ and $T(a,\cdot)$ are integrable on $(qa,a)$ for almost every $a$. Integrating the equality for $H_L$ with respect to $b$ and using Lemma~\ref{per}, we get
\[
 C_3(a)=\frac{\displaystyle\int_{qa}^a \lambda(a,b)
 [L(a,b)+T(a,b)]\,db}
 {\displaystyle\int_{qa}^a \lambda(a,b)\,db}.
\]
The denominator is positive. Consequently,
\[
 I_L(a)\le2\int_{qa}^a \lambda(a,b)|L(a,b)+T(a,b)|\,db.
\]
Using the estimate for $\lambda(a,b)$ and making the change of variable from $b$ to $c$ in the integral involving $T$, we conclude that
\begin{equation}\label{IE}
 I_L(a)\le C_q aE(a).
\end{equation}
The analogous inequalities for the other sides are obtained by reflections and permutation of the coordinates. Integrating them with weight $a^{-2}$, summing over the sides, and using~\eqref{Eest}, we obtain the required estimate~\eqref{BN}.
\end{proof}

\begin{center}
 {\bf\S~4. Proof of the Two-Dimensional Theorems}
\end{center}
\begin{lemma}\label{extension}
If $f$ satisfies condition~\eqref{zero} and vanishes almost everywhere for $d(x)<\delta$, then $f=0$ almost everywhere in $S$.
\end{lemma}
\begin{proof}
Since $f$ is locally integrable and vanishes almost everywhere for $d(x)<\delta$, we have $f\in L^1(S)$. We use a recurrence relation for the primitive (see~\cite{Volchkovs}, Lemmas 3--6). Consider the primitive
\[
 F(a,b)=\int_0^a\int_0^b f(u,v)\,dv\,du,\quad 0<a\le1/2,\quad 0<b\le1/2.
\]
It is zero whenever $\min(a,b)<\delta$. For $a\le b$, put

\[
 k=[(b-a)/(\beta a)]+1,\quad b'=b-k\beta a,
\]
so that $qa\le b'<a$. The rectangle $[qa,a]\times[b',b]$ can be partitioned into $k$ squares belonging to the family. Each square has side length $\beta a$, the first coordinate of its center equals $(1+q)a/2$, and the second belongs to the interval $[(1+q)a/2,1/2]$. The integral over this rectangle is zero, and hence
\[
 F(a,b)=F(qa,b)+F(a,b')-F(qa,b').
\]
For $b<a$, we use the symmetric relation. After two successive applications of the recurrence relation, the minimum of the coordinates of each point at which $F$ is evaluated is at most $\rho$ times the original minimum, where $\rho=1/(1+\beta)<1$. Indeed, after the first application, the minima of the coordinates of two of the three points at which $F$ is evaluated do not exceed $qa\le\rho a$. For the third point $(a,b')$, after the next application of the recurrence relation, the minima of the coordinates do not exceed either $qb'$ or $\min(b',a-\beta b')$. If $b'\le\rho a$, the latter minimum is at most $\rho a$. If $b'>\rho a$, then
\[
 a-\beta b'<a-\beta\rho a=\rho a.
\]
Thus in every case, after two applications of the relation, the minimum of the coordinates is at most $\rho a$. None of the coordinates increases in this process. Consequently, after finitely many applications, only values of $F$ at points whose smallest coordinate is less than $\delta$ remain. All these values are zero. Hence $F=0$ on $(0,1/2)^2$. Taking the mixed derivative in the sense of distributions gives $f=0$ almost everywhere there. Reflecting the square in the lines
\[
 x_1=1/2,\quad x_2=1/2,
\]
we obtain the assertion throughout $S$.
\end{proof}

\begin{proof}[Proof of Theorem~\ref{local}]
Choose $\delta$ so small that the product of the constants in~\eqref{N} and~\eqref{BN}, multiplied by $\delta$, is less than one. Then
$\mathcal N\le C_q\delta C'_q\mathcal N$. By Lemma~\ref{primitive}, $\mathcal N$ is finite. Consequently,
\[
 \mathcal N=0,\quad \mathcal B=0.
\]
By the definition of $\mathcal B$ and the periodicity of the functions $H_i$, the equality $\mathcal B=0$ implies that $H_i=0$ almost everywhere on $D_\delta$. Formula~\eqref{U} then gives $U_i=0$ almost everywhere in the same region. Equality~\eqref{der} implies that $f_i=0$ almost everywhere on $D_\delta$ for each of the four sides. The corresponding regions cover all points $x\in S$ for which $d(x)<\delta$, since for a nearest side the distances of the second coordinate to the endpoints of its interval are at least the distance to the chosen side, and $a>qa$. Applying Lemma~\ref{extension} completes the proof.
\end{proof}

\begin{proof}[Proof of Corollary~\ref{side}]
Let $J$ be a closed interval contained in $(0,1)$. The assumption of the corollary and the compactness of the corresponding interval on each side of the square imply that, for sufficiently small $c>0$,
\[
 \int_0^c\int_J |f_i(a,t)|\,dt\,da<\infty
\]
for every index $i$. Indeed, the interval is covered by finitely many neighborhoods $U_y$, and for sufficiently small $c$ their union contains the corresponding rectangle inside the square. Taking $J=[1/4,3/4]$, we obtain~\eqref{moment}. By the absolute continuity of the Lebesgue integral, $L_{i,J}(\varepsilon)\to0$ for every closed interval $J\subset(0,1)$. Theorem~\ref{local} now implies that $f=0$ almost everywhere in $S$.
\end{proof}

\begin{proof}[Proof of the sufficiency part of Theorem~\ref{main}]
For brevity, write $W(\varepsilon)=W_{\eta,\phi}(\varepsilon)$. For $\eta>0$, conditions~\eqref{liminf} take the form
\[
 W(\varepsilon)=O(\varepsilon^{-\eta}),\quad
 \liminf_{\varepsilon\to0+}\varepsilon^\eta W(\varepsilon)=0.
\]
For $\eta=0$, they become
\[
 W(\varepsilon)=O\left(\ln\frac1\varepsilon\right),\quad
 \liminf_{\varepsilon\to0+}\frac{W(\varepsilon)}{\ln(1/\varepsilon)}=0.
\]

Let $J$ be a closed interval contained in $(0,1)$. For sufficiently small $\varepsilon$ and
\[
 s\in[\varepsilon,\varepsilon/q],\quad t\in J
\]
we have
\[
 d=s,\quad e\ge c_J>0.
\]
The weight is bounded below by $\phi(c_J)(\varepsilon/q)^{-\eta}$, and the points of integration belong to $S_\varepsilon$. Therefore,
\begin{equation}\label{Wside}
 L_{i,J}(\varepsilon)\le C_{J,q,\eta,\phi}\varepsilon^\eta W(\varepsilon).
\end{equation}
For $\eta>0$, choose a nonincreasing sequence $\varepsilon_\nu\to0$ along which $\varepsilon_\nu^\eta W(\varepsilon_\nu)\to0$. Inequality~\eqref{Wside} shows that this sequence satisfies condition~\eqref{localmass} simultaneously for all $i$ and $J$. Moreover, $L_{i,[1/4,3/4]}(\varepsilon)=O(1)$. Partitioning $(0,\delta_0)$ into intervals $[q^{j+1}\delta_0,q^j\delta_0]$, we bound the integral over each interval by $q^j\delta_0 L_{i,[1/4,3/4]}(q^{j+1}\delta_0)=O(q^j)$. The series of these bounds converges.

For $\eta=0$, the estimate $W(\varepsilon)=O(\ln(1/\varepsilon))$ and inequality~\eqref{Wside} show that the contribution of each of these intervals to the integral in~\eqref{moment} is at most $Cq^j(1+j)$. The series of these bounds converges, so condition~\eqref{moment} holds. To verify condition~\eqref{localmass}, take $\varepsilon_j=\varepsilon_0q^{2j}$ and put
\[
 b_j=\int_{\{q\varepsilon_j<d(x)<\varepsilon_j/q\}}
                |f(x)|\phi(e(x))\,dx .
\]
The sets of integration are pairwise disjoint, and hence
\[
 \sum_{j=1}^N b_j\le W(q\varepsilon_N).
\]
The second of the above conditions for $\eta=0$ and the monotonicity of $W$ imply that there exists a sequence $N_\nu\to\infty$ such that $W(q\varepsilon_{N_\nu})/N_\nu\to0$. Indeed, if $q\varepsilon_{N+1}<\varepsilon\le q\varepsilon_N$, then
\[
 W(q\varepsilon_N)\le W(\varepsilon),\quad \ln(1/\varepsilon)=O(N+1).
\]
Consequently,
\[
 \liminf_{j\to\infty} b_j=0.
\] On the region of integration in the definition of $L_{i,J}(\varepsilon_j)$, for sufficiently large $j$, we have
\[
 \phi(e)\ge\phi(c_J)>0,\quad d=s\in[\varepsilon_j,\varepsilon_j/q].
\]
Thus $L_{i,J}(\varepsilon_j)\le b_j/\phi(c_J)$. Choose a subsequence of $b_j$ tending to zero. The corresponding sequence of $\varepsilon_j$ is independent of $J$ and $i$. Applying Theorem~\ref{local} yields the required conclusion.
\end{proof}

\begin{center}
 {\bf\S~5. The Higher-Dimensional Case}
\end{center}

Let $n\ge3$ and put $m=n-1$. Number the faces of the cube $S$ from $1$ to $2n$. If the $i$th face lies in the hyperplane $x_j=0$, denote by $f_i(s,t)$ the value of $f(x)$ at $x_j=s$. For a face lying in the hyperplane $x_j=1$, define $f_i(s,t)$ analogously, with $x_j=1-s$. In both cases, the vector $t\in(0,1)^m$ consists of the remaining coordinates of $x$ in increasing order of their indices. Put
\[
 I(a)=(qa,1-qa),\quad h=\beta a,\quad
 H_i(a,t)=\int_{qa}^a f_i(s,t)\,ds,
 \quad 0<a<A.
\]
For each fixed $a$, the function $H_i(a,\cdot)$ is defined almost everywhere on $I(a)^m$ and is integrable there.

\begin{lemma}\label{difference}
Suppose that condition~\eqref{zero} holds. Then for each $0<a<A$,
\begin{equation}\label{mixed}
 \Delta_{h,1}\cdots\Delta_{h,m}H_i(a,b)=0
 \quad\text{for almost every }b\in(qa,1-a)^m,
\end{equation}
where $\Delta_{h,j}H(b)=H(b+he_j)-H(b)$ and $e_j$ is the $j$-th standard basis vector in $\R^m$.

If $L\subset I(a)$ is an interval of length $h$, then
\begin{equation}\label{fold}
 \int_{I(a)^m}|H_i(a,t)|\,dt
 \le C a^{-m}\int_{E(a,L)}|H_i(a,t)|\,dt,
\end{equation}
where
\[
 E(a,L)=\{t\in I(a)^m: t_j\in L\text{ for at least one }j\},
\]
and $C$ depends only on $n$ and $q$.
\end{lemma}
\begin{proof}
For $b\in(qa,1-a)^m$, consider the cube
\[
 [qa,a]\times\prod_{j=1}^m[b_j,b_j+h]
\]
in the space of variables $(s,t)$. Half its side length is $h/2$, and the minimum distance from its center to the faces of $S$ is $(1+q)a/2$. Indeed, all the coordinates $t_j$ of the center lie in the interval $[(1+q)a/2,1-(1+q)a/2]$. Since $\alpha=\beta/(1+q)$, condition~\eqref{zero} gives
\[
 \int_{\prod_j[b_j,b_j+h]}H_i(a,t)\,dt=0.
\]
Differentiating this equality with respect to all the coordinates of $b$ in the sense of distributions, we obtain~\eqref{mixed}.

For brevity, write $H(t)=H_i(a,t)$. Let $t'_j\in L$ differ from $t_j$ by an integer multiple of $h$. This number is unique unless it is an endpoint of $L$. For $J\subset\{1,\ldots,m\}$, let $t^J$ denote the point obtained by replacing $t_j$ with $t'_j$ for $j\in J$. Then
\begin{equation}\label{foldidentity}
 H(t)=\sum_{\varnothing\ne J\subset\{1,\ldots,m\}}
 (-1)^{|J|+1}H(t^J)
 \quad\text{almost everywhere}.
\end{equation}
Indeed, on each region on which $t_j-t'_j=k_jh$ for fixed integers $k_j$, the mixed difference with steps $k_jh$ can be expressed as a finite signed sum of translates of the mixed difference with step $h$. More precisely, if $T_{h,j}$ denotes translation by $he_j$, then
\[
 \Delta_{kh,j}=
 \begin{cases}
 \displaystyle\sum_{\ell=0}^{k-1}T_{\ell h,j}\Delta_{h,j},&k>0,\\
 \displaystyle-\sum_{\ell=k}^{-1}T_{\ell h,j}\Delta_{h,j},&k<0,\\
 0,&k=0.
 \end{cases}
\]
All the vertices of the rectangular boxes arising in the computation of the mixed differences belong to $I(a)^m$, and the initial points of the mixed differences with step $h$ belong to $(qa,1-a)^m$. Thus~\eqref{mixed} applies. If some $k_j=0$, the mixed difference vanishes identically. Expanding the mixed difference gives~\eqref{foldidentity}. The exceptional null sets remain null sets under all the translations used.

Integrate the absolute value of the right-hand side of~\eqref{foldidentity}. In each coordinate that is replaced, the map $t_j\mapsto t'_j$ is a translation on each of at most $2+1/h$ intervals. Consequently,
\[
 \int_{I(a)^m}|H(t^J)|\,dt
 \le (2+1/h)^{|J|}\int_{E(a,L)}|H(t)|\,dt.
\]
Summing over $J$, we obtain inequality~\eqref{fold}.
\end{proof}

\begin{lemma}\label{normalprimitive}
Suppose that $f$ satisfies~\eqref{zero} and that for some $\gamma>0$ the inequality
\begin{equation}\label{Hdec}
 \sum_i\int_{I(a)^m}|H_i(a,t)|\,dt\le C a^\gamma.
\end{equation}
holds for all sufficiently small $a>0$. Suppose further that there exists a nonincreasing sequence $\varepsilon_\nu\to0$ such that, for every compact set $T\subset(0,1)^m$,
\begin{equation}\label{residue}
 \lim_{\nu\to\infty}\sum_i\int_{\varepsilon_\nu}^{\varepsilon_\nu/q}
 \int_T |f_i(s,t)|\,dt\,ds=0.
\end{equation}
Then, for some $a_*>0$, there exist functions $U_i(a,t)$ defined for
\[
 0<a<a_*,\quad t\in I(a)^m,
\]
for which
\begin{equation}\label{Udec}
 \int_{I(a)^m}|U_i(a,t)|\,dt
 \le \frac{C a^\gamma}{1-q^\gamma}.
\end{equation}
For every $0<b\le a<a_*$ and almost every $t\in I(a)^m$, one has
\begin{equation}\label{normal}
 \int_b^a f_i(s,t)\,ds=U_i(a,t)-U_i(b,t).
\end{equation}
\end{lemma}
\begin{proof}
Choose $a_*\in(0,1/2)$ so that inequality~\eqref{Hdec} holds for $a<a_*$. Put
\[
 U_i(a,t)=\sum_{j=0}^\infty H_i(q^ja,t),\quad
 0<a<a_*,\quad t\in I(a)^m.
\]
Since $I(a)\subset I(q^ja)$, the series converges absolutely in $L^1(I(a)^m)$, and summing the estimates~\eqref{Hdec} gives~\eqref{Udec}.
On the open set $\mathcal D=\{(a,t): 0<a<a_*,\ t\in I(a)^m\}$, it also converges in $L^1_{\mathrm{loc}}$.

We prove that $\partial U_i/\partial a=f_i(a,t)$ in the sense of distributions on $\mathcal D$. Let $D\subset\mathcal D$ be an arbitrary compact set. On $D$, we have $\varepsilon_\nu<a$ for sufficiently large $\nu$. Choose $k=k(a,\nu)$ so that
$\varepsilon_\nu\le q^k a<\varepsilon_\nu/q$. Then
\[
 \int_{\varepsilon_\nu}^a f_i(s,t)\,ds
 =\sum_{j=0}^{k-1}H_i(q^ja,t)
 +\int_{\varepsilon_\nu}^{q^ka}f_i(s,t)\,ds.
\]
The first term converges to $U_i$ in $L^1$ on $D$, since the norm of the remainder in $L^1(I(a)^m)$ is at most
$C(q^ka)^\gamma/(1-q^\gamma)$. The second term tends to zero in $L^1$ on $D$ by condition~\eqref{residue}, since the projection of $D$ onto the space of variables $t$ is a compact subset of $(0,1)^m$. Differentiation in the sense of distributions gives the required equality.

By Fubini's theorem and the one-dimensional characterization of weak derivatives, the values of $U_i$ can be modified on a null set so that, for almost every $t$, the function $a\mapsto U_i(a,t)$ is locally absolutely continuous. We show that after this modification estimate~\eqref{Udec} remains valid for every $a\in(0,a_*)$. By Fubini's theorem, it remains valid for almost every $a$. For fixed $a$, choose a sequence $a_\ell\to a$ for which estimate~\eqref{Udec} holds at each $a_\ell$, and apply Fatou's lemma to the functions $|U_i(a_\ell,t)|\chi_{I(a_\ell)^m}(t)$. For every $t\in I(a)^m$, we have $t\in I(a_\ell)^m$ for all sufficiently large~$\ell$, and for almost every $t$ the absolute continuity property holds. Applying the fundamental theorem of calculus for $0<b\le a<a_*$, we obtain equality~\eqref{normal} for almost every $t\in I(a)^m$.
\end{proof}

\begin{lemma}\label{fullprimitive}
Under the assumptions of Lemma~\ref{normalprimitive}, the limit
\[
 F(x)=\lim_{\varepsilon\to0+}\int_{\prod_{j=1}^n[\varepsilon,x_j]}
 f(z)\,dz
\]
exists locally uniformly in $x\in S_-=(0,1/2)^n$.
For $a=\min_j x_j<a_*$, the following estimate holds:
\begin{equation}\label{Fdec}
 |F(x)|\le C''a^\gamma.
\end{equation}
In the sense of distributions, one has
\begin{equation}\label{derF}
 \frac{\partial^n F}{\partial x_1\cdots\partial x_n}=f
 \quad\text{in }S_-.
\end{equation}
\end{lemma}
\begin{proof}
For
\[
 x\in S_-,\quad 0<\varepsilon\le\min_j x_j
\]
define
\[
 F_\varepsilon(x)=\int_{\prod_j[\varepsilon,x_j]} f(z)\,dz.
\]
If
\[
 b\le\min_j x_j,\quad b<a_*,
\]
then the difference between the integrals corresponding to
\[
 \varepsilon=qb,\quad \varepsilon=b
\]
can be written as a sum of $n$ integrals over rectangular boxes. In the $i$th rectangular box, $z_i\in[qb,b]$, and each of the remaining sides is of the form $[qb,x_j]$ or $[b,x_j]$. This decomposition is obtained by changing the lower limits of integration one at a time. All coordinates $t_j$ lie in $I(b)$, apart from the endpoints of the intervals. Hence inequality~\eqref{Hdec} yields the estimate
\begin{equation}\label{shell}
 |F_{qb}(x)-F_b(x)|\le C b^\gamma.
\end{equation}
It follows that for any integers $l>j\ge0$,
\[
 |F_{q^lb}(x)-F_{q^jb}(x)|
 \le C b^\gamma\sum_{\nu=j}^{l-1}q^{\nu\gamma}
 \le\frac{C b^\gamma q^{j\gamma}}{1-q^\gamma}.
\]
Consequently, the sequence $F_{q^jb}(x)$ converges as $j\to\infty$.

For arbitrary $\varepsilon\in[qb,b]$, the corresponding interval $[qb,b]$ in each rectangular box is replaced by $[\varepsilon,b]$. By~\eqref{normal}, integration over this interval in each term gives the difference $U_i(b,t)-U_i(\varepsilon,t)$. The vectors $t$ belong to $I(b)^m\subset I(\varepsilon)^m$. Estimating the integrals of the absolute values of these differences by~\eqref{Udec} and summing over $i$, we obtain
\begin{equation}\label{partial}
 |F_\varepsilon(x)-F_b(x)|\le C'(b^\gamma+\varepsilon^\gamma).
\end{equation}
Estimates~\eqref{shell} and~\eqref{partial} imply the existence of the limit
\[
 F(x)=\lim_{\varepsilon\to0+}F_\varepsilon(x).
\]
Let $a=\min_j x_j<a_*$. Since $F_a(x)=0$, summing inequalities~\eqref{shell} gives estimate~\eqref{Fdec} with constant $C''=C/(1-q^\gamma)$.
To prove that $F_\varepsilon\to F$ locally uniformly, take an arbitrary compact subset of $(0,1/2)^n$ and choose $b<a_*$ smaller than all coordinates of its points. For $q^{j+1}b\le\varepsilon\le q^jb$, estimates~\eqref{shell} and~\eqref{partial} give the uniform bound $|F_\varepsilon(x)-F(x)|\le C_b q^{j\gamma}$. The mixed derivative of $F_\varepsilon$ equals $f$ in the sense of distributions in the region where $x_j>\varepsilon$ for every $j$, as follows by successive integration by parts. Passing to the limit in the sense of distributions gives
equality~\eqref{derF}.
\end{proof}

\begin{lemma}\label{recurrence}
Let $F$ be the function from Lemma~\ref{fullprimitive}, and let
\[
 x\in S_-,\quad a=\min_j x_j,\quad h=\beta a.
\]
Put
\[
 k_j=\left[\frac{x_j-a}{h}\right]+1,
 \quad x'_j=x_j-k_jh.
\]
For $J\subset\{1,\ldots,n\}$, let $x^J$ denote the point obtained from $x$ by replacing $x_j$ with $x'_j$ for $j\in J$. Then
\begin{equation}\label{rec}
 F(x)=\sum_{\varnothing\ne J\subset\{1,\ldots,n\}}
 (-1)^{|J|+1}F(x^J).
\end{equation}

\end{lemma}
\begin{proof}
We partition a rectangular box into cubes as in~\cite{Volchkovs} (Lemmas 3--6). The definition of $k_j$ implies that $qa\le x'_j<a$, and for at least one $j$,
\[
 x_j=a,\quad x'_j=qa.
\]
The rectangular box
\[
 \prod_j[x'_j,x_j]
\]
can be partitioned into cubes of side length $h$. In each such cube, the coordinate corresponding to the chosen minimal $x_j$ ranges over the interval $[qa,a]$. The remaining coordinates of the center lie between $(1+q)a/2$ and $1/2$. Thus the minimum distance from the center to the boundary of $S$ is $(1+q)a/2$. The equality $\alpha(1+q)a=h$ and condition~\eqref{zero} give
\[
 \int_{\prod_j[x'_j,x_j]} f(z)\,dz=0.
\]

If $\varepsilon<qa$, then the integral over the indicated rectangular box equals the mixed finite difference
\[
 F_\varepsilon(x)+\sum_{\varnothing\ne J\subset\{1,\ldots,n\}}
 (-1)^{|J|}F_\varepsilon(x^J).
\]
This quantity is zero. Passing to the limit as $\varepsilon\to0+$ in each of the finitely many terms, we obtain equality~\eqref{rec}.

\end{proof}

\begin{lemma}\label{criterion}
If conditions~\eqref{zero}, \eqref{Hdec}, and~\eqref{residue} hold with $\gamma>\Gamma_n$, then $f=0$ almost everywhere in $S$.
\end{lemma}
\begin{proof}
Lemmas~\ref{fullprimitive} and~\ref{recurrence} imply the existence of a primitive $F$ satisfying~\eqref{Fdec}, \eqref{derF}, and~\eqref{rec}.
At each step from $x$ to $x^J$, at least one coordinate decreases by at least $\beta a$, and all the coordinates that are changed become smaller than the previous minimum $a$. Let $x^{(0)},\ldots,x^{(n)}$ be the points arising in any $n$ successive steps, and put $a_l=\min_j x_j^{(l)}$. We prove the inequality
\begin{equation}\label{ndcontraction}
 a_n\le\rho a_0,\quad \rho=\frac1{1+\beta}.
\end{equation}

If at some step a coordinate attaining the initial minimum is changed, then its value by the final step is at most $a_0-\beta a_n$. If none of these coordinates is changed, then at most $n-1$ distinct coordinates have been changed in the $n$ steps. At least one of them must have been changed twice. After its first change it is smaller than $a_0$, and at its second change it decreases by at least $\beta a_n$. In both cases, $a_n\le a_0-\beta a_n$, which proves~\eqref{ndcontraction}.

After $nl$ applications of~\eqref{rec}, we obtain at most $(2^n-1)^{nl}$ signed terms, and the minimum of the coordinates of every point at which $F$ is evaluated is at most $\rho^l/2$. For sufficiently large $l$, estimate~\eqref{Fdec} applies. We obtain
\[
 |F(x)|\le C''2^{-\gamma}
 \left((2^n-1)^n\rho^\gamma\right)^l\longrightarrow0,
\]
since $\gamma>\Gamma_n$. By~\eqref{derF}, the function $f$ vanishes almost everywhere in $S_-$. Reflections of individual coordinates $x_j\mapsto1-x_j$ preserve all the assumptions of the lemma, so $f$ also vanishes almost everywhere in the other $2^n-1$ open parts of the cube. Since these $2^n$ open parts cover $S$ up to a null set, we obtain $f=0$ almost everywhere in $S$.
\end{proof}

For brevity, write $W(\varepsilon)=W_f(\varepsilon)$.

\begin{lemma}\label{Hweight}
If the first condition in~\eqref{ndassum} holds, then inequality~\eqref{Hdec} holds for some $\gamma>\Gamma_n$.
\end{lemma}
\begin{proof}
Let $a>0$ be sufficiently small. Choose the largest integer $k\ge0$ satisfying $q^k\ge C_* a$. Then
$C_*a\le q^k<C_*a/q$.
The interval
\[
 L(a)=[uq^k,uq^k+\beta a]
\]
is contained in $q^k[u,v]\subset\mathcal G$, since
$(v-u)q^k\ge\beta a$. Moreover,
\[
 2a\le uq^k,\quad uq^k+\beta a\le vq^k<\frac{vC_*}{q}a.
\]
In particular, for small $a$ we have $L(a)\subset I(a)\cap(0,1/2)$.

Apply Lemma~\ref{difference} with $L=L(a)$ and estimate the integral of $|H_i|$ in terms of the integral of $|f_i|$ over the set
\[
 Z_i(a)=[qa,a]\times E(a,L(a))
\]
in the space of variables $(s,t)$. On this set, $qa\le d(x)\le a$ and one of the coordinates $t_j$ belongs to $L(a)$, so the corresponding distance $d_j$ to the face equals $t_j$. Consequently,
\[
 d_j\in\mathcal G,\quad
 2d(x)\le d_j<\frac{vC_*}{q^2}d(x)< C_0 d(x).
\]
Thus $Z_i(a)\subset\Omega$ up to a null set. On this set, $w\ge a^{-P}$, and the set is contained in $S_{qa}$. We therefore have
\[
 \int_{I(a)^m}|H_i(a,t)|\,dt
 \le C a^{-(n-1)} \int_{Z_i(a)}|f_i(s,t)|\,ds\,dt
 \le C a^{P-(n-1)}W(qa).
\]
Choosing $\Gamma_n<\gamma<P-(n-1)-\eta$, we obtain inequality~\eqref{Hdec} both for $\eta>0$ and for $\eta=0$, since $a^\tau\ln(1/a)\to0$ for every $\tau>0$.
\end{proof}

\begin{lemma}\label{resweight}
The second condition in~\eqref{ndassum} implies the existence of a sequence satisfying condition~\eqref{residue}.
\end{lemma}
\begin{proof}
Let $T\subset(0,1)^m$ be an arbitrary compact set. The distances from the coordinates $t_j$ of points $t\in T$ to the endpoints of $(0,1)$ are bounded below by a positive number. Consequently, for small $\varepsilon$, if
\[
 \varepsilon\le s\le\varepsilon/q,\quad t\in T,
\]
then $d(x)=s$, and
\begin{equation}\label{sideweight}
 w_0(x)=s^{-\eta}\prod_{j=2}^n\phi(d_{(j)}(x))\ge c_T\varepsilon^{-\eta}.
\end{equation}
All the $d_{(j)}$ for $j\ge2$ are bounded below by a positive number, so the product of the corresponding values of $\phi$ is bounded below by a positive constant. The entire region of integration is contained in $S_\varepsilon$.

For $\eta>0$, choose a nonincreasing sequence $\varepsilon_\nu\to0$ along which $\varepsilon_\nu^\eta W(\varepsilon_\nu)\to0$. Estimate~\eqref{sideweight} implies, for all sufficiently small $\varepsilon$,
\[
 \sum_i\int_\varepsilon^{\varepsilon/q}\int_T|f_i(s,t)|\,dt\,ds
 \le 2n c_T^{-1}\varepsilon^\eta W(\varepsilon).
\]
Consequently, the chosen sequence satisfies condition~\eqref{residue} for every compact set $T$.

Let $\eta=0$. Fix $\varepsilon_0\in(0,q/2)$ and set $b_j=\varepsilon_0q^{2j}$ ($j\ge0$). The sets $\{x: b_j\le d(x)\le b_j/q\}$ are pairwise disjoint. Let $M_j$ denote the integral of $|f|w$ over the corresponding set. Then
\[
 \sum_{j=0}^J M_j\le W(b_J).
\]
If $b_{J+1}<\varepsilon\le b_J$, then
\[
 W(b_J)\le W(\varepsilon),\quad \ln(1/\varepsilon)=O(J+1).
\]
The second condition in~\eqref{ndassum} therefore gives $$\liminf_{J\to\infty}W(b_J)/(J+1)=0.$$ In particular, $\liminf_{j\to\infty} M_j=0$. Otherwise, the indicated sum would be bounded below by a positive constant times $J$ for all sufficiently large $J$.

Choose a strictly increasing sequence $j_\nu\to\infty$ such that $M_{j_\nu}\to0$, and put $\varepsilon_\nu=b_{j_\nu}$. For sufficiently large $\nu$, the regions of integration in~\eqref{residue} lie in the set of integration defining $M_{j_\nu}$, and the weight is bounded below by a positive constant in view of~\eqref{sideweight}. Hence the expression under the limit sign in~\eqref{residue} is bounded above by $2n c_T^{-1}M_{j_\nu}$, which tends to zero. Since the chosen sequence is independent of $T$, condition~\eqref{residue} follows.
\end{proof}
Lemmas~\ref{Hweight} and~\ref{resweight} show that the assumptions of Lemma~\ref{criterion} are satisfied. Applying that lemma proves the sufficiency part of Theorem~\ref{ndmain}.

\begin{center}
 {\bf\S~6. Nonzero Solutions of Equation~\eqref{zero} and Sharpness of the Uniqueness Conditions}
\end{center}
Let
 $n\ge2$,  $0<\alpha<1$.
In dimension two, to construct an example we may likewise choose arbitrary numbers $u,v$ in the interval $(qA,1/2)$ satisfying $u<v$, and put \[\mathcal G=\bigcup_{k\ge0}q^k[u,v].\]
\begin{lemma}\label{g}
There exists a nonzero real-valued function $g\in C^\infty(0,1)$ with the following properties:
\begin{gather}
 \int_{qa}^a g(s)\,ds=\int_{1-a}^{1-qa}g(s)\,ds=0,\quad 0<a\le A,\label{gperiod}\\
  g(s)=0\quad\text{if }\min(s,1-s)\in\mathcal G,\label{ggap}\\
 g(qs)=q^{-1}g(s),\quad
 g(1-qs)=q^{-1}g(1-s),\quad 0<s<1/2.\label{gscale}
\end{gather}
\end{lemma}
\begin{proof}
Take a nonzero real-valued function
$\psi\in C_c^\infty(qA,A)$ supported in a sufficiently small neighborhood of $1/2$ that does not intersect either $[u,v]$ or $[1-v,1-u]$.
On each interval $[q^{k+1}A,q^k A]$, $k\ge0$, define $G(s)=\psi(q^{-k}s)$. On the reflected interval $[1-q^k A,1-q^{k+1}A]$, define $G(s)=\psi(1-q^{-k}(1-s))$. For $k=0$, the two definitions agree on the central interval $[qA,A]$, since $1-A=qA$. In all other cases, the intervals have disjoint interiors. The function vanishes near their common endpoints, so $G\in C^\infty(0,1)$.

By construction,
\[
 G(qa)=G(a),\quad G(1-qa)=G(1-a)
\]
for $0<a\le A$. Setting $g=G'$, we obtain~\eqref{gperiod}. Differentiating the same equalities gives~\eqref{gscale}. The function $G$ is zero on the left-hand intervals $q^k[u,v]$ and on their reflections. Therefore~\eqref{ggap} holds. Finally, $g$ does not vanish identically, since $\psi$ is nonzero and has compact support.
\end{proof}

\begin{lemma}\label{product}
Let $g$ be the function constructed in Lemma~\ref{g}. Then the function
\begin{equation}\label{fstar}
 f_*(x)=\prod_{j=1}^n g(x_j)
\end{equation}
is a nonzero solution of equation~\eqref{zero} belonging to $C^\infty(S)$. Moreover, for $n\ge3$, it vanishes on~$\Omega$.
\end{lemma}
\begin{proof}
For any cube in the family, centered at $y\in S$, there is an index $j_0$ such that $d_{j_0}(y)=d(y)$. The projection of the cube onto the $j_0$th coordinate axis is either $[qa,a]$ or $[1-a,1-qa]$, where $a=(1+\alpha)d(y)\le(1+\alpha)/2=A$. Let $I_j(y)$ denote the projection of the cube onto the $j$th coordinate axis. By Fubini's theorem,
\[
 \int_{Q_\alpha(y)}f_*(x)\,dx
 =\prod_{j=1}^n\int_{I_j(y)}g(s)\,ds,
\]
where $Q_\alpha(y)$ is the cube centered at $y\in S$ with side length $2\alpha d(y)$. Equalities~\eqref{gperiod} imply that at least one of the factors on the right-hand side is zero. Since $g\not\equiv0$ and $g\in C^\infty(0,1)$, we have $f_*\not\equiv0$ and $f_*\in C^\infty(S)$. If
$
 n\ge3$, $x\in\Omega$
then at least one of the quantities $d_j(x)$ belongs to $\mathcal G$, and by~\eqref{ggap} the corresponding factor is zero, so $f_*(x)=0$.
\end{proof}

\begin{lemma}\label{cells}
For every $\eta\ge0$ and every admissible $\phi$, one has
\[
 \int_{S_\varepsilon}|f_*(x)|d(x)^{-\eta}\prod_{j=2}^n\phi(d_{(j)}(x))\,dx
 \asymp B_\eta(\varepsilon),\quad\varepsilon\to0+.
\]
\end{lemma}
\begin{proof}
Let $J_j$ denote the interval $(q^{j+1}/2,q^j/2)$, $j\ge0$. From~\eqref{gscale}, for every $j\ge0$ we obtain
\[
 \int_{J_j}|g(s)|\,ds=M_-,\quad
 \int_{1-J_j}|g(s)|\,ds=M_+,
\]
where $M_-,M_+$ are independent of $j$, and at least one of these constants is positive. Here $1-J_j=\{1-s: s\in J_j\}$. Indeed, upon making the change of variable $s=q^jt$, we have $|g(q^jt)|q^j=|g(t)|$. For the second integral, the analogous equality is used after reflection $s\mapsto1-s$.

Put $\varepsilon_N=q^N/2$ for $N\in\N$. Up to a null set, the cube $S_{\varepsilon_N}$ is partitioned into rectangular boxes in which each quantity $d_l$ ranges over $(q^{j_l+1}/2,q^{j_l}/2)$ for $0\le j_l<N$. In a fixed part of the cube, corresponding to the choice of the left or right half-interval for each coordinate, the integral of $|f_*|$ over every rectangular box is the same product of the corresponding one-dimensional integrals. These products are finite, and at least one of them is positive.

Let
\[
 k=\max_l j_l,\quad j_{l_0}=k.
\]
On this rectangular box, $q^{k+1}/2<d<q^k/2$, and the minimum distance $d$ corresponds to one of the coordinates with index $j_l=k$. In estimating the product in~\eqref{natural} from above, one excludes one of the indices for which $j_l=k$. Any such choice of $l_0$ yields the same upper bound, since the corresponding factors $\phi(q^{j_l}/2)$ are equal. Consequently,
\[
 d^{-\eta}\prod_{j=2}^n\phi(d_{(j)})
 \le 2^\eta q^{-\eta(k+1)}\prod_{l\ne l_0}\phi(q^{j_l}/2).
\]
Condition~\eqref{phicond} implies that
\[
 \sum_{j=0}^\infty \phi(q^j/2)<\infty,
\]
since for $j\ge1$ the integral
\[
 \int_{q^j/2}^{q^{j-1}/2}\phi(t)\,dt/t
\]
is at least $\ln(1/q)\phi(q^j/2)$.
Denote the integral of $|f_*|w_0$ over $S_\varepsilon$ by $W_0(\varepsilon)$. Grouping the rectangular boxes according to $k$ and summing over all possible indices $l_0$, we obtain
\[
 W_0(\varepsilon_N)
 \le C\sum_{k=0}^{N-1}q^{-\eta k}
       \left(\sum_{j=0}^k\phi(q^j/2)\right)^{n-1}
 \le C'\sum_{k=0}^{N-1}q^{-\eta k}.
\]
For the lower bound, fix a part of the cube in which the product of the corresponding one-dimensional integrals is positive, and consider only the rectangular boxes indexed by $(k,0,\ldots,0)$ for $0\le k<N$. On each of them, $d\le q^k/2$, and all the remaining ordered distances are at least $q/2$. Thus the weight is at least $2^\eta q^{-\eta k}\phi(q/2)^{n-1}$. We obtain
\[
 W_0(\varepsilon_N)\ge c\sum_{k=0}^{N-1}q^{-\eta k}.
\]
For $\eta=0$, the sum equals $N$, whereas for $\eta>0$ it is comparable to $q^{-\eta N}$. For an arbitrary sufficiently small $\varepsilon$, choose $N$ such that
\[
 \varepsilon_{N+1}<\varepsilon\le\varepsilon_N.
\]
The functions $W_0$ and $B_\eta$ are nonincreasing in $\varepsilon$. Moreover, the ratios
\[
 \frac{B_\eta(\varepsilon_{N+1})}{B_\eta(\varepsilon_N)}
\]
are bounded above independently of $N$. The two-sided estimate thus remains valid for all sufficiently small $\varepsilon$. This proves the lemma.
\end{proof}

\begin{proof}[Sharpness in Theorems~\ref{main} and~\ref{ndmain}]
For $n=2$, the weights in~\eqref{natural} and~\eqref{W} coincide. Applying Lemma~\ref{cells} to $f_*$ yields~\eqref{sharp}. For $n\ge3$, Lemma~\ref{product} shows that $f_*$ vanishes on $\Omega$, and hence the integrals with weights $w$ and $w_0$ coincide. Applying Lemma~\ref{cells} gives the required estimate~\eqref{ndsharp}.
\end{proof}

\begin{proof}[Proof of Corollary~\ref{sqrt}]
Since
\[
 e\le d_1+d_2\le2e,\quad d_1d_2=de,
\]
the weight in~\eqref{sqrtcrit} is comparable to $e^{1/4}d^{-1/2}$. Applying Theorem~\ref{main} with
\[
 \eta=1/2,\quad \phi(t)=t^{1/4},
\]
we obtain $f=0$ almost everywhere in $S$. For the same choice of $\eta$ and $\phi$, estimate~\eqref{sharp} and the above comparison of weights show that the nonzero solution $f_*\in C^\infty(S)$ of equation~\eqref{zero} from Theorem~\ref{main} satisfies
\[
 \int_{S_\varepsilon}|f_*(x)|\frac{(d_1(x)+d_2(x))^{3/4}}{\sqrt{d_1(x)d_2(x)}}\,dx
 \asymp\varepsilon^{-1/2},\quad\varepsilon\to0+.
\]
Thus the growth rate in~\eqref{sqrtcrit} is sharp.
\end{proof}

\newpage
\begin{center}
 {\bf\S~7. The Case $\alpha=1$}
\end{center}
\begin{proof}[Proof of Theorem~\ref{endpoint}]
For $\alpha=1$, the integral in~\eqref{zero} corresponding to the center $y=(1/2,\ldots,1/2)$ is a finite Lebesgue integral over the entire cube $S$, so $f\in L^1(S)$. For $x\in[0,1/2]^n$, put
\[
 F(x)=\int_{\prod_{j=1}^n[0,x_j]}f(z)\,dz.
\]
Since $f$ is integrable, $F$ is continuous and vanishes whenever at least one coordinate of $x$ is zero.

Let
\[
 a=\min_j x_j>0.
\]
For each $j$, put
\[
 k_j=[ x_j/a],\quad x'_j=x_j-k_ja\in[0,a).
\]
For at least one $j$, we have
\[
 x'_j=0,\quad k_j=1.
\]
The rectangular box
\[
 \prod_j[x'_j,x_j]
\]
can be partitioned into cubes of side length $a$, for each of which the minimum distance from the center to the boundary of $S$ is $a/2$. Thus the integral over the rectangular box is zero. Expressing it in terms of $F$, we get
\[
 F(x)=\sum_{\varnothing\ne J\subset\{1,\ldots,n\}}
 (-1)^{|J|+1}F(x^J),
\]
where $x^J$ is obtained from $x$ by replacing the coordinates indexed by $J$ with $x'_j$.

Fix a positive integer $N$ and consider points $x$ whose coordinates are nonnegative integer multiples of $1/N$. All coordinates of the points $x^J$ are then also nonnegative integer multiples of $1/N$. We prove that $F(x)=0$ by induction on the integer
\[
 N\sum_{j=1}^n x_j.
\]
If at least one coordinate is zero, the assertion has already been proved. Otherwise, for each nonempty $J$, no coordinate of $x^J$ exceeds the corresponding coordinate of $x$, and at least one of them decreases by at least $1/N$. Thus for every point $x^J$ the indicated integer is strictly smaller than for $x$. By the induction hypothesis, all the terms on the right-hand side of the recurrence relation vanish, and hence $F(x)=0$. Consequently, $F=0$ at rational points and, by continuity, throughout $(0,1/2)^n$. Taking the mixed derivative in the sense of distributions and reflecting in the hyperplanes $x_j=1/2$, we conclude that $f=0$ almost everywhere.
\end{proof}

\bigskip

\begin{samepage}
\textit{Valery V. Volchkov}

\textit{Donetsk State University},

\textit{24 Universitetskaya St., Donetsk 283001};

\textit{Institute of Applied Mathematics and Mechanics},

\textit{74 Rosa Luxemburg St., Donetsk 283048}

https://orcid.org/0009-0006-9953-728X  

e-mail: valeriyvolchkov@gmail.com

\end{samepage}
\bigskip
\begin{samepage}

\textit{Vitaly V. Volchkov}

\textit{Donetsk State University},

\textit{24 Universitetskaya St., Donetsk 283001};

\textit{Institute of Applied Mathematics and Mechanics},

\textit{74 Rosa Luxemburg St., Donetsk 283048}

https://orcid.org/0000-0003-4274-0034  

 e-mail: volna936@gmail.com

\end{samepage}
\end{document}